\documentclass[11pt]{amsart}
\usepackage[T1]{fontenc}
\usepackage[utf8]{inputenc}
\usepackage{lmodern}
\usepackage{amsmath,amssymb,amsthm}
\usepackage[margin=1.1in]{geometry}
\usepackage{microtype}
\usepackage{tikz-cd}
\usepackage[colorlinks=true,linkcolor=blue,citecolor=blue,urlcolor=blue]{hyperref}

\newtheorem{theorem}{Theorem}
\newtheorem{proposition}{Proposition}
\newtheorem{lemma}{Lemma}
\newtheorem{corollary}{Corollary}
\theoremstyle{remark}
\newtheorem{remark}{Remark}
\newcommand{\Z}{\mathbb Z}
\newcommand{\Q}{\mathbb Q}
\newcommand{\FP}{\mathrm{FP}}
\newcommand{\Gcd}{\operatorname{Gcd}}
\newcommand{\Ghd}{\operatorname{Ghd}}
\newcommand{\cdim}{\operatorname{cd}}
\newcommand{\hdim}{\operatorname{hd}}
\newcommand{\bcd}{\underline{\operatorname{cd}}}
\newcommand{\bgd}{\underline{\operatorname{gd}}}
\newcommand{\coker}{\operatorname{coker}}

\newcommand{\Hom}{\operatorname{Hom}}
\newcommand{\Ext}{\operatorname{Ext}}

\newcommand{\condref}[1]{\textup{(\ref{#1})}}
\newcommand{\limone}{\varprojlim\nolimits^{1}}

\title{ Elementary amenable groups of type FP$_\infty$ and Gorenstein integral dimensions}
\author[]{Konstantinos Golfis}
\date{}

\begin{document}

\begin{abstract}
We prove that an elementary amenable group is of type $\FP_\infty$ over
$\Z$ if and only if its integral Gorenstein homological and cohomological
dimensions are equal and finite. Equivalently, its integral Gorenstein
cohomological dimension equals its finite Hirsch length. We use an equivariant epimorphism from the first cohomology of a countably infinite locally finite normal subgroup onto an integral completion quotient. This construction detects a dimension increase in suitable extensions.
As a consequence, the integral Bredon cohomological dimension equals the
finite Hirsch length precisely for groups of type $\FP_\infty$. For countable elementary amenable groups of finite Hirsch
length, we determine both the integral Gorenstein and the Bredon
cohomological dimensions.
\end{abstract}
\maketitle
\raggedbottom

\section*{Introduction}

Cohomological finiteness conditions give several characterizations of
elementary amenable groups of type $\FP_\infty$. Kropholler proved that
soluble groups of type $\FP_\infty$ are virtually of type $\FP$
\cite{Kropholler93}. For soluble groups, this property is also related
to constructibility and to the equality of virtual cohomological
dimension and Hirsch length; see \cite[Theorem 1.1]{MN10}. Kropholler, Mart\'inez-P\'erez and Nucinkis
\cite[Theorem 1.1]{KMN} established a common characterization for
elementary amenable groups: type $\FP_\infty$, constructibility, being
virtually of type $F$, being virtually of type $\FP$, and admitting a
cocompact classifying space for proper actions are equivalent.

The present paper is motivated by recent joint work of Emmanouil,
the author and Ren \cite{EGR}, which studies Gorenstein dimensions
and their relation to Hirsch length. In particular, that work proves
that $\Gcd_kG=\Ghd_kG$ for every group of type $\FP_\infty$ over a
commutative ring $k$ \cite[Theorem 3.1]{EGR}. For virtually soluble groups that are virtually torsion-free,
the converse under the finiteness hypothesis was also proved
in \cite[Proposition~4.10]{EGR}. After reading that paper,
Peter Kropholler asked whether the equality of the two finite integral
Gorenstein dimensions characterizes elementary amenable groups of
type $\FP_\infty$. We answer this question affirmatively.
More precisely, Theorem~\ref{thm:main} shows that, for an elementary
amenable group $G$,
\[
\begin{aligned}
 G\text{ is of type }\FP_\infty\text{ over }\Z
 &\quad\Longleftrightarrow\quad
 \Gcd_{\Z}G=\Ghd_{\Z}G<\infty\\
 &\quad\Longleftrightarrow\quad
 \Gcd_{\Z}G=h(G)<\infty.
\end{aligned}
\]
Thus the classical finiteness conditions can also be detected by
integral Gorenstein dimensions, without assuming that $G$ is
torsion-free or finitely generated.

Kropholler, Mart\'inez-P\'erez and Nucinkis
\cite[Conjecture~1.4]{KMN} proposed two further characterizations of
type $\FP_\infty$ for elementary amenable groups. Writing $\bcd G$ for
integral Bredon cohomological dimension with respect to finite subgroups, these are
\begin{align}
 \cdim_{\Q}G &= h(G)<\infty, \tag{KMN i}\label{cond:kmn-rational}\\
 \bcd G &= h(G)<\infty. \tag{KMN ii}\label{cond:kmn-bredon}
\end{align}
We establish the second characterization in Corollary~\ref{cor:bredon-criterion}. In geometric terms,
an elementary amenable group of finite Hirsch length $d$ admits a
$d$-dimensional classifying space for proper actions precisely when it
is of type $\FP_\infty$. The first characterization remains open. We note that it is stronger than the characterization proved
here. Indeed, for elementary amenable groups of finite integral
Gorenstein cohomological dimension, the comparison results used below
give
\[
 h(G)\leq\cdim_{\Q}G\leq\Gcd_{\Z}G;
\]
see \cite[Theorem A]{KMP} and \cite[Theorem 3.5(1)]{Talelli}.
Consequently, the rational conjecture would imply the implication
$\Gcd_{\Z}G=h(G)<\infty\Rightarrow G\text{ is of type }\FP_\infty$. Additionally, for countable elementary amenable groups it is equivalent to Talelli's question whether $\Gcd_{\Q}G=\Gcd_{\Z}G$ (see Remark~\ref{rem:rational-gap}).

As to the structure of this paper, we first recall the required facts about inverse sequences, completions
and the Milnor exact sequence. We then construct two epimorphisms
relating group cohomology to completion quotients. These yield the
extension result of Proposition~\ref{prop:extension}, which detects
nonzero group ring cohomology one degree above the cohomological
dimension of the quotient. We apply this result to the largest normal
locally finite subgroup to prove Theorem~\ref{thm:main}. The final
section gives the Bredon consequences.

\section*{Inverse sequences and the Milnor exact sequence}

All group cohomology is taken with left modules. For an inverse sequence
of modules $(B_n,v_n:B_{n+1}\to B_n)$, write
\[
 \Delta_B:\prod_{n\geq1}B_n\longrightarrow\prod_{n\geq1}B_n,\qquad
 (b_n)_n\longmapsto (b_n-v_n(b_{n+1}))_n.
\]
Then
\begin{equation}\label{eq:lim-description}
 \ker\Delta_B=\varprojlim_nB_n,\qquad
 \coker\Delta_B=\limone_nB_n,\qquad
 \varprojlim\nolimits^p_nB_n=0\quad(p\geq2).
\end{equation}
Thus $\limone$ is right exact on inverse sequences. It vanishes for
a constant inverse sequence with identity transition maps, and more
generally for a Mittag--Leffler sequence. In particular, it vanishes when
all transition maps are surjective. The same statements hold for modules over
any ring: products are exact, and $\Delta_B$ is a module homomorphism.

Let $(m_n)_{n\geq1}$ be a sequence of positive integers such that
$m_n\mid m_{n+1}$ and $m_n\to\infty$. For an abelian group $M$, set
\[
 \widehat M=\varprojlim_n M/m_nM,\qquad
 \iota_M:M\longrightarrow\widehat M,\quad
 x\longmapsto(x+m_nM)_n.
\]
There is a short exact sequence of inverse sequences
\[
 0\longrightarrow(m_nM)_n\longrightarrow(M)_n
   \longrightarrow(M/m_nM)_n\longrightarrow0.
\]
The transition maps are inclusions $m_{n+1}M\hookrightarrow m_nM$
in the first sequence, identities in the second, and the reduction maps
\[
 u_n:M/m_{n+1}M\longrightarrow M/m_nM,\qquad
 x+m_{n+1}M\longmapsto x+m_nM
\]
in the third. The maps $u_n$ are well-defined because
$m_{n+1}M\subseteq m_nM$, and are surjective by lifting the same
representative $x$. The full inverse-limit exact sequence is
\begin{equation}\label{eq:full-limit}
\begin{aligned}
 0&\longrightarrow\varprojlim_n m_nM
 \longrightarrow\varprojlim_n M
 \longrightarrow\varprojlim_n(M/m_nM)\\
 &\longrightarrow\limone_n m_nM
 \longrightarrow\limone_n M
 \longrightarrow\limone_n(M/m_nM)\longrightarrow0.
\end{aligned}
\end{equation}
Here $\varprojlim_n m_nM=\bigcap_n m_nM$ and the inverse limit of the
constant sequence is $M$. Under the latter identification, the map to
$\widehat M$ sends $x$ to $(x+m_nM)_n$, so it is precisely $\iota_M$.
The last two derived limits in \eqref{eq:full-limit} vanish. Consequently,
\[
 0\longrightarrow\bigcap_n m_nM\longrightarrow M
 \xrightarrow{\iota_M}\widehat M
 \longrightarrow\limone_n m_nM\longrightarrow0,
\]
and hence
\begin{equation}\label{eq:completion-limone}
 \coker\iota_M\cong\limone_n m_nM.
\end{equation}
If $M$ is free abelian, then $\bigcap_n m_nM=0$, so $\iota_M$ is
injective.

If $L=\bigcup_{n\geq1}L_n$ is an increasing countable union of subgroups
and $M$ is an $L$-module, there is a first-quadrant spectral sequence
\[
 E_2^{p,q}=\varprojlim\nolimits_n^p H^q(L_n,M)
 \Longrightarrow H^{p+q}(L,M).
\]
Its transition maps are restriction maps. Since only columns $p=0,1$
can be nonzero, it collapses and gives the Milnor exact sequence
\begin{equation}\label{eq:milnor}
 0\longrightarrow\limone_n H^{j-1}(L_n,M)
 \longrightarrow H^j(L,M)
 \longrightarrow\varprojlim_n H^j(L_n,M)\longrightarrow0
 \quad(j\geq1).
\end{equation}
See \cite[Theorem II.3]{BK} and the reference there to
\cite[Th\'eor\`eme 4.2]{Jensen}.

\section*{Two epimorphism lemmas}
The following two lemmas will be used together. The first constructs a quotient
of $H^1(T,\Z G)$ on which the action of $Q=G/T$ is explicit.
The second gives a condition under which this quotient has nonzero
cohomology in degree $\cdim_{\Z}Q$.
\begin{lemma}\label{lem:kernel-completion}
Let
\[
 1\longrightarrow T\longrightarrow G
 \xrightarrow{\rho}Q\longrightarrow1
\]
be an extension with $T$ countably infinite and locally finite.
Choose an exhaustion $T=\bigcup_{n\geq1}F_n$ by strictly increasing
finite subgroups, and set $m_n=|F_n|$. There is an epimorphism of
left $\Z Q$-modules
\[
 \Theta:H^1(T,\Z G)\longrightarrow\widehat{\Z Q}/\Z Q.
\]
The source carries the usual quotient action, and the completion is
taken with respect to $(m_n)$, with componentwise left $Q$-action.
\end{lemma}

\begin{proof}
Let $\pi:\Z G\to\Z Q$ be induced by $\rho$.
For a finite subgroup $F\leq T$, put $N_F=\sum_{f\in F}f$.
An element of $\Z G$ is fixed by $F$ exactly when its coefficients are
constant on the left $F$-orbits in $G$. Therefore
\begin{equation}\label{eq:norm-image}
 (\Z G)^F=N_F\Z G,\qquad \pi((\Z G)^F)=|F|\Z Q.
\end{equation}
Moreover,
\begin{equation}\label{eq:finite-acyclic}
 H^j(F,\Z G)=0\quad(j>0).
\end{equation}
Indeed, the restriction of $\Z G$ to $F$ is induced from a free abelian
group, and induction agrees with coinduction for finite $F$; apply
Shapiro's lemma \cite[Chapter III]{Brown}.

Let $c:T\to \Z G$ be a cocycle, with convention
$c(st)=c(s)+s c(t)$. By \eqref{eq:finite-acyclic}, there are local
primitives $a_n\in \Z G$ such that
\[
 c(t)=(t-1)a_n\qquad(t\in F_n).
\]
Both $a_n$ and $a_{n+1}$ are primitives on $F_n$, so
$a_{n+1}-a_n\in (\Z G)^{F_n}$. Thus
$\pi(a_{n+1})-\pi(a_n)\in m_n\Z Q$, and
$(\pi(a_n)+m_n\Z Q)_n$ is an element of $\widehat{\Z Q}$.
Define
\begin{equation}\label{eq:theta-cocycles}
 \Theta([c])=(\pi(a_n)+m_n\Z Q)_n+\Z Q.
\end{equation}
Changing $a_n$ by another primitive changes it by an element of
$(\Z G)^{F_n}$, whose image lies in $m_n\Z Q$. Replacing $c$ by the
cohomologous cocycle $c+(t\mapsto(t-1)a)$ permits the primitives
$a_n+a$, and changes the completion element by the diagonal element
$\pi(a)\in \Z Q$. Hence $\Theta$ is well-defined. Choosing sums of
primitives shows that it is additive.

To prove surjectivity, let $\widehat s=(s_n+m_n\Z Q)_n\in\widehat{\Z Q}$,
with $s_n\in \Z Q$. Choose $a_1\in \Z G$ with $\pi(a_1)=s_1$.
Compatibility gives $s_{n+1}-s_n\in m_n\Z Q$. By
\eqref{eq:norm-image}, choose $b_n\in (\Z G)^{F_n}$ with
$\pi(b_n)=s_{n+1}-s_n$, and set $a_{n+1}=a_n+b_n$.
Then $\pi(a_n)=s_n$ and $a_{n+1}-a_n\in (\Z G)^{F_n}$ for all $n$.
The formula
\[
 c(t)=(t-1)a_n\qquad(t\in F_n)
\]
is independent of $n$: for $k\geq n$, the difference
$a_k-a_n=\sum_{i=n}^{k-1}b_i$ is fixed by $F_n$.
For $s,t\in T$, choose $n$ containing both; the formula on $F_n$
gives $c(st)=c(s)+s c(t)$. Thus $c$ is a cocycle and
$\Theta([c])=\widehat s+\Z Q$.

Finally, we verify $Q$-linearity. For $g\in G$, the usual action on
cocycles is
\[
 (g\cdot c)(t)=g\,c(g^{-1}tg).
\]
Fix $n$ and choose $k\geq n$ with $g^{-1}F_ng\subseteq F_k$.
Then $ga_k$ is a local primitive for $g\cdot c$ on $F_n$.
Since $a_k-a_n\in (\Z G)^{F_n}$,
\[
 \pi(ga_k)+m_n\Z Q=\rho(g)\pi(a_n)+m_n\Z Q.
\]
It follows that $\Theta(g\cdot[c])=\rho(g)\Theta([c])$.
For $u\in T$, the cocycle identity gives
\[
 (u\cdot c)(t)-c(t)=(t-1)c(u),
\]
so $T$ acts trivially on $H^1(T,\Z G)$ and the action factors through
$Q$. Therefore $\Theta$ is an epimorphism of left $\Z Q$-modules.
\end{proof}

\begin{remark}\label{rem:milnor-theta}
The epimorphism of underlying abelian groups also follows directly
from the Milnor exact sequence. By \eqref{eq:finite-acyclic},
\[
 H^1(T,\Z G)\cong\limone_n (\Z G)^{F_n}.
\]
The transition maps are inclusions
$(\Z G)^{F_{n+1}}\hookrightarrow (\Z G)^{F_n}$, since restriction in degree
zero sends an invariant element to itself. Put
$K_n=\ker(\pi:(\Z G)^{F_n}\to m_n\Z Q)$. Equation~\eqref{eq:norm-image}
gives a short exact sequence of inverse sequences
\[
 0\longrightarrow(K_n)_n\longrightarrow((\Z G)^{F_n})_n
 \xrightarrow{\pi}(m_n\Z Q)_n\longrightarrow0.
\]
Since $\varprojlim_n^2K_n=0$, there is an epimorphism
\begin{equation}\label{eq:norm-limone}
 H^1(T,\Z G)\cong\limone_n(\Z G)^{F_n}
 \twoheadrightarrow\limone_n m_n\Z Q
 \cong\widehat{\Z Q}/\Z Q.
\end{equation}
This is precisely $\Theta$. Indeed, with the convention for $\Delta$
in \eqref{eq:lim-description}, the Milnor identification sends $[c]$
to $[(a_n-a_{n+1})_n]$. The completion connecting map sends
$(s_n+m_n\Z Q)_n+\Z Q$ to $[(s_n-s_{n+1})_n]$.
Taking $s_n=\pi(a_n)$ identifies \eqref{eq:norm-limone}
with \eqref{eq:theta-cocycles}.

However, the individual $(\Z G)^{F_n}$ need not be $Q$-modules:
the subgroups $F_n$ need not be normal in $G$. Thus this
inverse-sequence argument alone does not establish equivariance.
We calculate the map by hand in the proof to verify that it respects
the quotient $Q$-action.
\end{remark}

\begin{lemma}\label{lem:top-completion}
Let $Q$ be a group with $\cdim_{\Z}Q=d<\infty$, and set
$D=H^d(Q,\Z Q)$. For any sequence $(m_n)$ as above,
there is an epimorphism of abelian groups
\[
 H^d(Q,\widehat{\Z Q}/\Z Q)\twoheadrightarrow
 \coker(\iota_D:D\longrightarrow\widehat D).
\]
If $D$ has an infinite cyclic direct summand as an abelian group,
the right-hand side is nonzero.
\end{lemma}

\begin{proof}
For an inverse sequence $(B_n,v_n)$ of left $\Z Q$-modules, we have
\begin{equation}\label{eq:top-limone}
 H^d(Q,\limone_n B_n)\cong\limone_n H^d(Q,B_n).
\end{equation}
Indeed, $H^d(Q,-)$ is right exact because $H^{d+1}(Q,-)=0$.
It also preserves products: for a fixed projective resolution
$P_\bullet$ of $\Z$, each $\Hom_{\Z Q}(P_i,-)$ preserves products,
and products are exact. Applying these facts to
$\limone_n B_n=\coker\Delta_B$ proves \eqref{eq:top-limone}.

Let $B_n=m_n\Z Q$ with inclusion transition maps. By
\eqref{eq:completion-limone},
\[
 H^d(Q,\widehat{\Z Q}/\Z Q)\cong\limone_n H^d(Q,m_n\Z Q).
\]
For each $n$, multiplication by $m_n$ gives an $\Z Q$-module isomorphism
\[
 \mu_n:\Z Q\xrightarrow{\cong}m_n\Z Q,\qquad s\longmapsto m_ns,
\]
because $\Z Q$ is torsion-free as an abelian group. Let
$k_n=m_{n+1}/m_n$ and let $j_n:m_{n+1}\Z Q\hookrightarrow m_n\Z Q$
be the inclusion. Then
\[
 j_n\mu_{n+1}=\mu_n(\times k_n).
\]
Writing $\mu_n^*=H^d(Q,\mu_n)$ and $j_n^*=H^d(Q,j_n)$,
we obtain the following isomorphism of inverse sequences.
\[
\begin{tikzcd}[row sep=1.5em,column sep=huge]
 \vdots \arrow[d] & \vdots \arrow[d]\\
 H^d(Q,m_{n+1}\Z Q)\arrow[d,"j_n^*"']&
 D\arrow[l,"\mu_{n+1}^*"',"\cong"]\arrow[d,"\times k_n"]\\
 H^d(Q,m_n\Z Q)\arrow[d,"j_{n-1}^*"']&
 D\arrow[l,"\mu_n^*"',"\cong"]\arrow[d,"\times k_{n-1}"]\\
 H^d(Q,m_{n-1}\Z Q)\arrow[d]&
 D\arrow[l,"\mu_{n-1}^*"',"\cong"]\arrow[d]\\
 \vdots&\vdots
\end{tikzcd}
\]
Consequently,
\[
 H^d(Q,\widehat{\Z Q}/\Z Q)
 \cong\limone_n H^d(Q,m_n\Z Q)
 \cong\limone_n(D,\times k_n).
\]

There is also a termwise epimorphism of inverse sequences.
Write $\lambda_n:D\to m_nD$ for $x\mapsto m_nx$.
\[
\begin{tikzcd}[row sep=1.5em,column sep=huge]
 \vdots\arrow[d]&\vdots\arrow[d]\\
 m_{n+1}D\arrow[d,hook,"\mathrm{incl.}"']&
 D\arrow[l,two heads,"\lambda_{n+1}"']\arrow[d,"\times k_n"]\\
 m_nD\arrow[d,hook,"\mathrm{incl.}"']&
 D\arrow[l,two heads,"\lambda_n"']\arrow[d,"\times k_{n-1}"]\\
 m_{n-1}D\arrow[d]&
 D\arrow[l,two heads,"\lambda_{n-1}"']\arrow[d]\\
 \vdots&\vdots
\end{tikzcd}
\]
The squares commute because $m_nk_n=m_{n+1}$. These maps need not
be isomorphisms, since $D$ may have torsion.
Right exactness of $\limone$ and \eqref{eq:completion-limone} give
\begin{equation}\label{eq:top-completion-epi}
 H^d(Q,\widehat{\Z Q}/\Z Q)\cong\limone_n(D,\times k_n)
 \twoheadrightarrow\limone_n m_nD
 \cong\coker\iota_D,
\end{equation}
as required.

Suppose now that $\Z$ is a direct summand of $D$. Choose homomorphisms
$i:\Z\to D$ and $p:D\to\Z$ with $pi=\mathrm{id}_{\Z}$.
They give a split epimorphism of multiplication towers:
\[
\begin{tikzcd}[row sep=1.5em,column sep=large]
 \vdots\arrow[d]&\vdots\arrow[d]&\vdots\arrow[d]\\
 \Z\arrow[r,"i"]\arrow[d,"\times k_n"']&
 D\arrow[r,two heads,"p"]\arrow[d,"\times k_n"]&
 \Z\arrow[d,"\times k_n"]\\
 \Z\arrow[r,"i"]\arrow[d,"\times k_{n-1}"']&
 D\arrow[r,two heads,"p"]\arrow[d,"\times k_{n-1}"]&
 \Z\arrow[d,"\times k_{n-1}"]\\
 \Z\arrow[r,"i"]\arrow[d]&
 D\arrow[r,two heads,"p"]\arrow[d]&\Z\arrow[d]\\
 \vdots&\vdots&\vdots
\end{tikzcd}
\]
The displayed rows correspond, from top to bottom, to levels
$n+1,n,n-1$. Every square commutes, since $i$ and $p$ commute with
integer multiplication. Applying $\limone$ gives
\[
 \limone_n(\Z,\times k_n)\xrightarrow{i_*}
 \limone_n(D,\times k_n)\xrightarrow{p_*}
 \limone_n(\Z,\times k_n),
 \qquad p_*i_*=\mathrm{id}.
\]
Thus $p_*$ is a split epimorphism. Since multiplication by $m_n$
identifies $\Z$ with $m_n\Z$ compatibly with the transitions,
\[
 \limone_n(\Z,\times k_n)
 \cong\limone_n m_n\Z
 \cong\widehat\Z/\Z\ne0.
\]
For the last nonvanishing, pass to a cofinal subsequence with strictly
increasing $m_n$. Each reduction between the finite cyclic quotients
is surjective with at least two elements in every fibre. Choosing two
lifts at each stage gives uncountably many elements of $\widehat\Z$,
whereas its diagonal subgroup $\Z$ is countable; compare
\cite[Example 3.5.5]{Weibel}.

This also proves nonvanishing of the specific target in
\eqref{eq:top-completion-epi}: restricting $i,p$ to
$m_n\Z,m_nD$ gives a split epimorphism of inclusion towers.
Hence
\[
 \coker\iota_D\cong\limone_n m_nD
 \twoheadrightarrow\limone_n m_n\Z
 \cong\widehat\Z/\Z\ne0.
\]
\end{proof}

\section*{The extension result}

For a group $L$, recall that the integral Gorenstein cohomological dimension and Gorenstein homological dimension are defined, respectively, as 
\[
 \Gcd_{\Z}L=\operatorname{Gpd}_{\Z L}\Z,\qquad
 \Ghd_{\Z}L=\operatorname{Gfd}_{\Z L}\Z.
\]
Analogously, we can define them over any commutative ring $k$. The following inequalities are well known :
\begin{align}
 \Gcd_{\Z}H&\leq\Gcd_{\Z}L &&(H\leq L),
 \label{eq:subgroup}\\
 \Gcd_{\Z}L&\leq\Gcd_{\Z}N+\Gcd_{\Z}(L/N)
 &&(N\trianglelefteq L).
 \label{eq:extension}
\end{align}
Also, a countable locally finite group has integral Gorenstein
cohomological dimension at most one. See
\cite[Section 2 and Corollary 3.4]{ET18}; the extension inequality
is \cite[Proposition 2.9]{ET18}. When ordinary cohomological
dimension is finite, it agrees with Gorenstein cohomological dimension.

\begin{proposition}\label{prop:extension}
Suppose
\[
 1\longrightarrow T\longrightarrow G\longrightarrow Q\longrightarrow1
\]
is an extension with $T$ countably infinite and locally finite.
Assume $\cdim_{\Z}Q=d<\infty$ and that $D=H^d(Q,\Z Q)$ has an infinite
cyclic direct summand as an abelian group.
Then
\[
 H^{d+1}(G,\Z G)\ne0
 \qquad\text{and}\qquad
 \Gcd_{\Z}G=d+1.
\]
\end{proposition}

\begin{proof}
Use the sequence $m_n=|F_n|$ from
Lemma~\ref{lem:kernel-completion}. Since $\cdim_{\Z}Q=d$, the functor
$H^d(Q,-)$ sends epimorphisms to epimorphisms. The two preceding lemmas
therefore give an epimorphism
\[
 H^d\bigl(Q,H^1(T,\Z G)\bigr)\twoheadrightarrow\coker(\iota_D)\ne0.
\]

We also have $H^j(T,\Z G)=0$ for $j\ne1$.
For $j=0$, an invariant element would have coefficients constant on
each infinite left $T$-orbit in $G$, contrary to finite support unless
it were zero. For $j\geq2$, this is immediate from
\eqref{eq:milnor} and \eqref{eq:finite-acyclic}.
See also \cite[Theorem 4.5]{DKLT}.

The first-quadrant Lyndon--Hochschild--Serre spectral sequence
\cite[Chapter VII]{Brown},
\[
 E_2^{p,q}=H^p\bigl(Q,H^q(T,\Z G)\bigr)
       \Longrightarrow H^{p+q}(G,\Z G),
\]
therefore has just the row $q=1$. Its collapse gives
\[
 H^{d+1}(G,\Z G)\cong H^d\bigl(Q,H^1(T,\Z G)\bigr)\ne0.
\]
Since $\Z G$ is projective as an $\Z G$-module, this implies
$\operatorname{Gpd}_{\Z G}\Z\geq d+1$: a Gorenstein projective resolution of
length at most $d$ would give $\Ext_{\Z G}^{d+1}(\Z,\Z G)=0$.
The reverse inequality follows from \eqref{eq:extension},
$\Gcd_{\Z}T\leq1$, and
$\Gcd_{\Z}Q=\cdim_{\Z}Q=d$.
\end{proof}

\begin{corollary}\label{cor:constructible}
In the extension of Proposition~\ref{prop:extension}, suppose instead
that $Q$ is a torsion-free constructible soluble group of Hirsch length
$d$. Then
\[
 H^{d+1}(G,\Z G)\ne0,\qquad \Gcd_{\Z}G=d+1.
\]
\end{corollary}

\begin{proof}
Such a group $Q$ is an inverse duality group over $\Z$:
$\cdim_{\Z}Q=d$ and $H^d(Q,\Z Q)$ is nonzero and free abelian;
see \cite[Proposition I.11 and its proof]{BK}.
Thus Proposition~\ref{prop:extension} applies.
\end{proof}

\section*{Elementary amenable groups}

\begin{theorem}\label{thm:main}
Let $G$ be an elementary amenable group. The following are equivalent:
\begin{enumerate}
\item\label{cond:main-fp} $G$ is of type $\FP_\infty$ over $\Z$,
\item\label{cond:main-hirsch} $\Gcd_{\Z}G=h(G)<\infty$,
\item\label{cond:main-equality} $\Gcd_{\Z}G=\Ghd_{\Z}G<\infty$.
\end{enumerate}
Equivalently, condition~\condref{cond:main-equality} characterizes the elementary amenable
groups that are virtually of type $\FP$, or virtually of type $F$.
\end{theorem}

\begin{proof}
First suppose that $G$ is of type $\FP_\infty$. By
\cite[Theorem 1.1]{KMN}, $G$ is virtually of type $\FP$, and hence has
finite virtual cohomological dimension. By
\cite[Proposition~3.5(i)]{EGR}, its integral Gorenstein cohomological
dimension agrees with this finite invariant. Equality
with the Gorenstein homological dimension follows from
\cite[Theorem 3.1]{EGR}. This proves $\condref{cond:main-fp}\Rightarrow\condref{cond:main-equality}$.

Suppose next that
$\Gcd_{\Z}G=\Ghd_{\Z}G=d<\infty$. Elementary amenable groups belong
to Kropholler's class $\mathbf{LH}\mathfrak F$, so Talelli's comparison
theorem \cite[Theorems~3.2 and~3.5(1)]{Talelli} gives
\[
 \cdim_{\Q}G=\Gcd_{\Q}G\leq\Gcd_{\Z}G=d.
\]
In particular $\hdim_{\Q}G<\infty$.
By \cite[Theorem A]{KMP}, $h(G)=\hdim_{\Q}G<\infty$.
Then \cite[Corollary 4.4]{EGR} gives
$h(G)=\Ghd_{\Z}G=d$. This proves $\condref{cond:main-equality}\Rightarrow\condref{cond:main-hirsch}$.

It remains to prove $\condref{cond:main-hirsch}\Rightarrow\condref{cond:main-fp}$. Assume
$\Gcd_{\Z}G=h(G)=d<\infty$. The preceding comparison and
\cite[Theorem A]{KMP} give
\[
 d=h(G)=\hdim_{\Q}G
   \leq\cdim_{\Q}G
   \leq\Gcd_{\Z}G=d.
\]
Let $T=\tau(G)$ be the largest normal locally finite subgroup of $G$.
The observation immediately following Conjecture 1.4 in \cite{KMN}
states that $h(G)=\cdim_{\Q}G<\infty$ implies that $G/T$ is of type
Bredon $F$. By \cite[Theorem 1.1]{KMN}, the quotient $Q=G/T$ is
constructible and of type $\FP_\infty$.

Choose a torsion-free soluble constructible subgroup $Q_0\leq Q$ of
finite index. Existence of such a subgroup follows from the structure
of elementary amenable $\FP_\infty$-groups in \cite{KMN}; see also
\cite[Corollary~I.12 and its proof]{BK}. Since $T$ is locally finite, additivity and
finite-index invariance of Hirsch length give
\[
 h(Q_0)=h(Q)=h(G)=d.
\]

Assume for a contradiction that $T$ is infinite. In the preimage of
$Q_0$ in $G$, take a subgroup $H$ generated by lifts of a finite
generating set of $Q_0$, together with countably infinitely many
distinct elements of $T$. Then $H$ is countable, maps onto $Q_0$,
and has countably infinite locally finite kernel $K=H\cap T$.
Here $K\trianglelefteq H$, since $T\trianglelefteq G$; equivalently,
$K$ is the kernel of the restricted quotient homomorphism.
The group $Q_0$ is finitely generated because it is of type
$\FP_\infty$, hence of type $\FP_1$.
Corollary~\ref{cor:constructible} applied to
\[
 1\longrightarrow K\longrightarrow H\longrightarrow Q_0
   \longrightarrow1
\]
gives $\Gcd_{\Z}H=d+1$, contradicting \eqref{eq:subgroup}:
\[
 \Gcd_{\Z}H\leq\Gcd_{\Z}G=d.
\]
Therefore $T$ is finite. Finite groups are of type $\FP_\infty$,
and this finiteness property is closed under extensions
\cite[Chapter VIII]{Brown}. Since $Q$ is of type $\FP_\infty$, so is
$G$. This proves $\condref{cond:main-hirsch}\Rightarrow\condref{cond:main-fp}$.

The equivalent formulations in the final sentence follow from
\cite[Theorem 1.1]{KMN}.
\end{proof}

\section*{Bredon dimension and proper actions}

Let $\mathfrak F$ denote the family of finite subgroups of a group $G$.
As recalled by Emmanouil and Talelli \cite[Introduction]{ET22}, for every
group $G$ one has
\begin{equation}\label{eq:bredon-comparison}
 \Gcd_{\Z}G
 \leq \mathfrak F\!\cdim G
 \leq \bcd G
 \leq \bgd G.
\end{equation}
Here, the dimension
$\mathfrak F\!\cdim G$ is the projective dimension of $\Z$ in the
exact structure on $\Z G$-modules whose short exact sequences split
upon restriction to every finite subgroup of $G$.

The Bredon cohomological dimension $\bcd G$ is the projective
dimension of the constant functor $\underline{\Z}$ in the category of
contravariant functors from the orbit category
$\mathcal O_{\mathfrak F}G$ to abelian groups. The objects of this
orbit category are the $G$-sets $G/H$ with $H$ finite, and its
morphisms are the $G$-maps. Finally, $\bgd G$ is the least dimension
of a model for $\underline EG$, that is, a $G$-CW-complex $X$ with
finite stabilizers such that $X^H$ is contractible for every finite
subgroup $H\leq G$.

\begin{corollary}\label{cor:bredon-criterion}
Let $G$ be an elementary amenable group. The following are equivalent.
\begin{enumerate}
\item\label{cond:bredon-fp}
  $G$ is of type $\FP_\infty$ over $\Z$.
\item\label{cond:bredon-gorenstein}
  $\Gcd_{\Z}G=h(G)<\infty$.
\item\label{cond:bredon-relative}
  $\mathfrak F\!\cdim G=h(G)<\infty$.
\item\label{cond:bredon-dimension}
  $\bcd G=h(G)<\infty$.
\item\label{cond:bredon-model}
  $G$ admits a finite-dimensional model for $\underline EG$
  of dimension $h(G)$.
\item\label{cond:bredon-cocompact}
  $G$ admits a cocompact model for $\underline EG$.
\end{enumerate}
\end{corollary}

\begin{proof}
Theorem~\ref{thm:main} gives $\condref{cond:bredon-fp}\Leftrightarrow\condref{cond:bredon-gorenstein}$, and
\cite[Theorem~1.1]{KMN} gives $\condref{cond:bredon-fp}\Leftrightarrow\condref{cond:bredon-cocompact}$. By
\cite[Theorem~A and the proposition following it]{KMP}, Talelli's
comparison for groups in $\mathbf{LH}\mathfrak F$ \cite{Talelli},
and \eqref{eq:bredon-comparison}, we have
\begin{equation}\label{eq:proper-chain}
 d=\hdim_{\Q}G
 \leq\cdim_{\Q}G=\Gcd_{\Q}G
 \leq\Gcd_{\Z}G
 \leq\mathfrak F\!\cdim G
 \leq\bcd G
 \leq\bgd G.
\end{equation}
It follows that
\[
 \condref{cond:bredon-model}
 \Rightarrow\condref{cond:bredon-dimension}
 \Rightarrow\condref{cond:bredon-relative}
 \Rightarrow\condref{cond:bredon-gorenstein}.
\]
Finally, if \condref{cond:bredon-fp} holds,
$G$ is virtually of type $\FP$ by \cite[Theorem~1.1]{KMN}, so it is
virtually torsion-free and has finite virtual cohomological dimension.
By \cite[Proposition~3.5(i)]{EGR} and \condref{cond:bredon-gorenstein} this dimension is $d$.
Mart\'inez-P\'erez and Nucinkis \cite[Corollary~5.2]{MN10} give a
model for $\underline EG$ of that dimension. This proves $\condref{cond:bredon-fp}\Rightarrow\condref{cond:bredon-model}$.
\end{proof}
\begin{corollary}\label{cor:countable-bredon}
Let $G$ be a countable elementary amenable group of finite Hirsch
length $d$. Then
\[
 \Gcd_{\Z}G=\mathfrak F\!\cdim G=\bcd G=
 \begin{cases}
  d   & \text{if $G$ is of type $\FP_\infty$ over $\Z$,}\\
  d+1 & \text{otherwise.}
 \end{cases}
\]
\end{corollary}

\begin{proof}
Flores and Nucinkis \cite[Theorem~1 and inequality~(2)]{FN} identify the Bredon
homological dimension with $d$ and give $\bcd G\leq d+1$ for countable
$G$. If $G$ is of type $\FP_\infty$, the claim follows from
Corollary~\ref{cor:bredon-criterion}. Otherwise Theorem~\ref{thm:main}
and \eqref{eq:proper-chain} give
\[
 d<\Gcd_{\Z}G\leq\mathfrak F\!\cdim G\leq\bcd G\leq d+1.
\]
\end{proof}

\begin{remark}\label{rem:rational-gap}
Talelli's question \cite{Talelli}, in the elementary amenable case, asks
whether $\Gcd_{\Q}G=\Gcd_{\Z}G$ for every elementary amenable group $G$.

Suppose that $G$ is countable. If $h(G)=\infty$, then
$\hdim_{\Q}G=\infty$ by \cite[Theorem~A]{KMP}, and therefore $\Gcd_{\Q}G=\Gcd_{\Z}G=\infty$. Suppose now that $d=h(G)<\infty$.
By \eqref{eq:proper-chain} and Corollary~\ref{cor:countable-bredon},
\[
 d\leq \cdim_{\Q}G=\Gcd_{\Q}G\leq\Gcd_{\Z}G\leq d+1,
\]
and $\Gcd_{\Z}G=d$ precisely when $G$ is of type $\FP_\infty$.
In particular, this sharpens the bound
$\Gcd_{\Z}G\leq\Gcd_{\Q}G+2$ of \cite[Corollary~4.9]{EGR} to
$\Gcd_{\Z}G\leq\Gcd_{\Q}G+1$.

It follows that any countable counterexample to Talelli's proposed
equality would satisfy
\[
 \cdim_{\Q}G=\Gcd_{\Q}G=h(G)=d
 \qquad\text{and}\qquad
 \Gcd_{\Z}G=d+1.
\]
Such a group would satisfy \eqref{cond:kmn-rational} while failing
to be of type $\FP_\infty$. Conversely, if a countable elementary
amenable group satisfies \eqref{cond:kmn-rational} and fails to be
of type $\FP_\infty$, then its rational and integral Gorenstein
cohomological dimensions are $d$ and $d+1$, respectively. Thus on the
class of countable elementary amenable groups the coefficient question
is equivalent to the characterization by \eqref{cond:kmn-rational}.
\end{remark}
\medskip
\noindent\textbf{Funding.} K.~Golfis was supported by the Hellenic Foundation for Research and Innovation (H.F.R.I.) under the ``3rd Call for H.F.R.I. Research Projects to Support Faculty Members and Researchers'', project number 24921.


\begin{thebibliography}{99}




\bibitem{BK}
M.~R. Bridson and P.~H. Kropholler,
\emph{Dimension of elementary amenable groups},
J. Reine Angew. Math. \textbf{699} (2015), 217--243.
\href{https://doi.org/10.1515/crelle-2013-0012}
{doi:10.1515/crelle-2013-0012}.

\bibitem{Brown}
K.~S. Brown,
\emph{Cohomology of Groups},
Graduate Texts in Mathematics, vol.~87,
Springer-Verlag, New York, 1982.

\bibitem{DKLT}
W. Dicks, P.~H. Kropholler, I.~J. Leary and S. Thomas,
\emph{Classifying spaces for proper actions of locally-finite groups},
J. Group Theory \textbf{5} (2002), no.~4, 453--480.
\href{https://doi.org/10.1515/jgth.2002.016}{doi:10.1515/jgth.2002.016}.

\bibitem{EGR}
I. Emmanouil, K. Golfis and W. Ren,
\emph{Gorenstein dimensions and Hirsch length of groups},
preprint, 2026, \href{https://arxiv.org/abs/2608.22386v2}
{arXiv:2608.22386v2}.

\bibitem{ET18}
I. Emmanouil and O. Talelli,
\emph{Gorenstein dimension and group cohomology with group ring coefficients},
J. Lond. Math. Soc. (2) \textbf{97} (2018), no.~2, 306--324.
\href{https://doi.org/10.1112/jlms.12103}{doi:10.1112/jlms.12103}.

\bibitem{ET22}
I. Emmanouil and O. Talelli,
\emph{On the Gorenstein cohomological dimension of group extensions},
J. Algebra \textbf{605} (2022), 403--428.
\href{https://doi.org/10.1016/j.jalgebra.2021.12.042}
{doi:10.1016/j.jalgebra.2021.12.042}.

\bibitem{FN}
R.~J. Flores and B.~E.~A. Nucinkis,
\emph{On Bredon homology of elementary amenable groups},
Proc. Amer. Math. Soc. \textbf{135} (2007), no.~1, 5--11.

\bibitem{Jensen}
C.~U. Jensen,
\emph{Les foncteurs d\'eriv\'es de $\varprojlim$ et leurs applications
en th\'eorie des modules},
Lecture Notes in Mathematics, vol.~254,
Springer-Verlag, Berlin--Heidelberg, 1972.
\href{https://doi.org/10.1007/BFb0058395}{doi:10.1007/BFb0058395}.

\bibitem{Kropholler93}
P.~H. Kropholler,
\emph{On groups of type $(\FP)_\infty$},
J. Pure Appl. Algebra \textbf{90} (1993), no.~1, 55--67.
\href{https://doi.org/10.1016/0022-4049(93)90136-H}
{doi:10.1016/0022-4049(93)90136-H}.

\bibitem{KMP}
P.~H. Kropholler and C. Mart\'inez-P\'erez,
\emph{Homological dimension of elementary amenable groups},
J. Reine Angew. Math. \textbf{766} (2020), 45--60.
\href{https://doi.org/10.1515/crelle-2019-0008}
{doi:10.1515/crelle-2019-0008}.

\bibitem{KMN}
P.~H. Kropholler, C. Mart\'inez-P\'erez and B.~E.~A. Nucinkis,
\emph{Cohomological finiteness conditions for elementary amenable groups},
J. Reine Angew. Math. \textbf{637} (2009), 49--62.
\href{https://doi.org/10.1515/CRELLE.2009.090}
{doi:10.1515/CRELLE.2009.090}.


\bibitem{MN10}
C. Mart\'inez-P\'erez and B.~E.~A. Nucinkis,
\emph{Virtually soluble groups of type $\FP_\infty$},
Comment. Math. Helv. \textbf{85} (2010), no.~1, 135--150.
\href{https://doi.org/10.4171/CMH/190}{doi:10.4171/CMH/190}.


\bibitem{Talelli}
O. Talelli,
\emph{On the Gorenstein and cohomological dimension of groups},
Proc. Amer. Math. Soc. \textbf{142} (2014), no.~4, 1175--1180.
\href{https://doi.org/10.1090/S0002-9939-2014-11883-1}
{doi:10.1090/S0002-9939-2014-11883-1}.

\bibitem{Weibel}
C.~A. Weibel,
\emph{An Introduction to Homological Algebra},
Cambridge Studies in Advanced Mathematics, vol.~38,
Cambridge University Press, Cambridge, 1994.
\href{https://doi.org/10.1017/CBO9781139644136}
{doi:10.1017/CBO9781139644136}.
\end{thebibliography}
\end{document}